\documentclass[11pt]{amsart}
\usepackage[letterpaper,margin=1in]{geometry}
\usepackage[T1]{fontenc}
\usepackage{lmodern}
\usepackage{amsmath,amssymb}
\usepackage{xcolor}
\usepackage{url}

\numberwithin{equation}{section}
\newtheorem{theorem}{Theorem}[section]
\newtheorem{conjecture}[theorem]{Conjecture}
\newtheorem{lemma}[theorem]{Lemma}
\newtheorem{claim}{Claim}
\DeclareMathOperator{\supp}{supp}
\DeclareMathOperator{\per}{per}

\title[The DKSS conjecture]{A proof of the Dasgupta--K\'arolyi--Serra--Szegedy conjecture}
\author{Yueyang Hao}
\address{College of Cryptology and Cyber Science, Nankai University, Tianjin 300350, P. R. China}
\author{Bo Ning}
\address{College of Computer Science, Nankai University, Tianjin 300350, P. R. China}
\email{bo.ning@nankai.edu.cn}
\thanks{Bo Ning was partially supported by the National Natural Science Foundation of China
(No.\ 12371350) and the Fundamental Research Funds for the Central Universities, Nankai
University (No.\ 63243151).}

\begin{document}

\begin{abstract}
In 2001, Dasgupta, K\'arolyi, Serra and Szegedy conjectured that if $Z$ is a nontrivial
finite abelian group and $1\le k<p(Z)$, where $p(Z)$ is the least prime divisor of $|Z|$,
then for any $k$ distinct elements $a_1,\ldots,a_k$ of $Z$ and any sequence
$b_1,\ldots,b_k$ in $Z$, there is a permutation $\sigma$ of $\{1,\ldots,k\}$ such that
the sums $a_i+b_{\sigma(i)}$ are pairwise distinct. This conjecture extends Alon's
theorem (2000) and strengthens Snevily's conjecture (1999) in the range $k<p(Z)$.
We prove this conjecture.
\end{abstract}

\maketitle

\section{Introduction}

In 1999, Snevily~\cite{ref7} conjectured that for any two $k$-element sets
$\{a_1,\ldots,a_k\}$ and $\{b_1,\ldots,b_k\}$ in a finite abelian group of odd
order there is a permutation $\sigma\in S_k$ such that the sums $a_i+b_{\sigma(i)}$
are pairwise distinct. Here, for a positive integer $n$, we write $[n]=\{1,\ldots,n\}$
and denote by $S_n$ the symmetric group on $[n]$.
In 2000, Alon~\cite{ref1} proved Snevily's conjecture for groups of odd prime order
$p$. Moreover, for any prime $p$ and $k<p$, he showed that the conclusion still holds
when repetitions are allowed in the second sequence. In 2001, Dasgupta, K\'arolyi,
Serra and Szegedy~\cite{ref3} proved Snevily's conjecture for cyclic groups of odd
order. They also extended Alon's theorem to cyclic $p$-groups and elementary
abelian $p$-groups for $k<p$. For a nontrivial finite abelian group $L$, let $p(L)$
denote the least prime divisor of $|L|$. In 2004, Gao and Wang~\cite{ref5} proved
Snevily's conjecture for finite abelian groups $Z$ of odd order under the assumption
$k<\sqrt{p(Z)}$. In 2011, Arsovski~\cite{ref2} proved Snevily's conjecture for
all finite abelian groups of odd order.

Motivated by Alon's theorem and their own results, Dasgupta, K\'arolyi, Serra and
Szegedy~\cite[p.~23]{ref3} proposed the following conjecture. Throughout, abelian
groups are written additively.

\begin{conjecture}[The DKSS conjecture]\label{conj:dkss}
Let $Z$ be a finite abelian group of order greater than one and let $1\le k<p(Z)$.
If $A=\{a_1,\ldots,a_k\}$ is a $k$-subset of $Z$ and $b_1,\ldots,b_k$ are elements
of $Z$, not necessarily distinct, then there is a permutation $\sigma\in S_k$ such that
\[
 a_1+b_{\sigma(1)},\ldots,a_k+b_{\sigma(k)}
\]
are pairwise distinct.
\end{conjecture}

The DKSS conjecture generalizes Alon's theorem and strengthens Snevily's conjecture
in the range $k<p(Z)$ by allowing repetitions in the second sequence.

Gao and Wang~\cite{ref5} proved Conjecture~\ref{conj:dkss} for abelian $p$-groups
under the stronger assumption $k<\sqrt{2p}$. Feng, Sun and Xiang~\cite[Theorem 1.6]{ref4}
proved Conjecture~\ref{conj:dkss} under the additional assumption that either $A$
or $\{b_1,\ldots,b_k\}$ is contained in a nontrivial subgroup $H$ of $Z$, where
$p(H)>k$ and every prime divisor of $|H|$ other than $p(H)$, if any, is greater than $k!$.
In particular, they proved Conjecture~\ref{conj:dkss} for all finite abelian $p$-groups
\cite[Corollary 1.7]{ref4}. They also deduced Conjecture~\ref{conj:dkss} for $k=3$ from
Theorem 1.6 of~\cite{ref4} and stated that the case $k=4$ follows from a case analysis
\cite[p.\ 428]{ref4}.

Furthermore, they proved Conjecture~\ref{conj:dkss} when $A=\{a,a+d,\ldots,a+(k-1)d\}$
for some $a,d\in Z$ with $d\ne 0$ \cite[Corollary 1.8]{ref4}. In 2026, Sun and
Zhao~\cite[Theorem 1.4]{ref8} extended the theorem of Feng, Sun and Xiang for
abelian $p$-groups to arbitrary finite $p$-groups, with sums replaced by products.

Our main result is the following.

\begin{theorem}\label{thm:main}
The DKSS conjecture is true.
\end{theorem}

The restriction $k<p(Z)$ is best possible (see also \cite[p.\ 427]{ref4}).
By Cauchy's theorem, $Z$ has a subgroup $A$ of order $p=p(Z)$. Let
$g\in A\setminus\{0\}$. Let the second sequence consist of $g$ and $p-1$ copies of $0$.
In any pairing, if $a\in A$ is paired with $g$, then $a+g$ is paired with $0$,
giving two equal sums.

In Section~\ref{sec:proof}, we prove Theorem~\ref{thm:main}. The proof includes four claims.

\section{Proof of Theorem \ref{thm:main}}\label{sec:proof}

Let $(Z,A,\mathbf b)$ satisfy the hypotheses of Conjecture~\ref{conj:dkss},
where $\mathbf b=(b_1,\ldots,b_k)$ and $B=\supp(\mathbf b)=\{b_i:i\in[k]\}$.
We distinguish copies of a repeated value by their indices. For a Sylow
$q$-subgroup $Q$ of $Z$, write $\pi_Q$ for the projection onto $Q$ in the Sylow
decomposition of $Z$. For a fixed $Q$, a set $X\subseteq Z$ and $y\in Q$, put
$X_y=X\cap\pi_Q^{-1}(y)$. We refer to the nonempty sets $X_y$ as the fibers of $X$
under $\pi_Q$. Put
\[
 h_Q=|\{y\in Q:|A_y|\ge 2\}|,\qquad r_Q=|\pi_Q(B)|.
\]
Thus $h_Q$ depends on $A$, and $r_Q$ on $B$. For a nonempty set $X\subseteq Z$, let
\[
 m_Q(X)=\max_{y\in Q}|X_y|.
\]
In particular, $m_Q(B)$ counts distinct values within a fiber, not their
multiplicities in $\mathbf b$.

For a finite abelian group $L$, let $\widehat L$ be the group of complex characters
of $L$. For $1\le j\le k$ and $\chi_1,\ldots,\chi_j\in\widehat Z$, put
\begin{equation}\label{eq:1}
 D_j(\chi_1,\ldots,\chi_j)=\det(\chi_i(a_\ell))_{i,\ell=1}^{j},\qquad
 P_j(\chi_1,\ldots,\chi_j)=\per(\chi_i(b_\ell))_{i,\ell=1}^{j}.
\end{equation}
When the characters are understood, we abbreviate these to $D_j$ and $P_j$, respectively.
By a result of Feng, Sun and Xiang~\cite[Proposition 2.2]{ref4}, if $D_kP_k\ne 0$
for some $\chi_1,\ldots,\chi_k\in\widehat Z$, then there is a permutation
$\sigma\in S_k$ such that
\[
 |\{a_i+b_{\sigma(i)}:i\in[k]\}|=k.
\]
Thus it suffices to find such characters. Moreover, if $Z$ is a $q$-group and $k<q$,
such characters exist by \cite[proof of Theorem 1.6, Case 1, p.\ 434]{ref4}, taking $H=Z$.

For a function $F:\widehat L\to\mathbb C$, we identify $L$ with its double dual and define
\[
 \widehat F(x)=\mathbb E_{\chi\in\widehat L}F(\chi)\overline{\chi(x)}
 \qquad (x\in L).
\]
By Fourier inversion~\cite[Section 4.1]{ref9},
\[
 F(\chi)=\sum_{x\in L}\widehat F(x)\chi(x)\qquad (\chi\in\widehat L).
\]
We use $\supp(F)=\{\chi\in\widehat L:F(\chi)\ne 0\}$ and
$\supp(\widehat F)=\{x\in L:\widehat F(x)\ne 0\}$. All probabilities and
expectations are with respect to the uniform distributions on the indicated finite sets.

\begin{lemma}[{Meshulam \cite[Theorem 1.2]{ref6}}]\label{lemma:meshulam}
Let $L$ be a nontrivial finite abelian group and let $F:\widehat L\to\mathbb C$
be a nonzero function. If $s=|\supp(\widehat F)|\le p(L)$, then
\[
 \mathbb P_{\chi\in\widehat L}(F(\chi)=0)\le\frac{s-1}{p(L)}.
\]
\end{lemma}
Indeed, applying Meshulam's inequality to $\widehat{F}$, with $1$ and $p(L)$ as the endpoints of the divisor interval containing $s$ (the same bound holds at either endpoint), gives
\[
|\supp(F)|\ge \frac{|L|}{p(L)}(p(L)+1-s),
\]
which yields the stated inequality since $\mathbb{P}_{\chi\in\widehat{L}}(F(\chi)=0)=1-|\supp(F)|/|L|$.

The following claim is obtained by applying Meshulam's inequality to the two factors of the direct sum (cf.~\cite[proof of Proposition 1.3]{ref6}).

\begin{claim}\label{cl:1}
Let $Z=H\oplus Q$, where $Q$ is the Sylow $q$-subgroup of $Z$ and $H\ne\{0\}$. Let $X\subseteq Z$ satisfy $|\pi_Q(X)|\ge 2$ and $|X|<p(Z)$, and let $m=m_Q(X)$. If a nonzero function $F:\widehat{Z}\to\mathbb{C}$ satisfies $\supp(\widehat{F})\subseteq X$ and $\supp(\widehat{F})$ meets a fiber of $X$ of minimum positive cardinality, then
\[
\mathbb{P}_{\chi\in\widehat{Z}}(F(\chi)=0)\le \frac{|X|-m}{p(Z)}.
\]
\end{claim}

\begin{proof}
Let $Y=\supp(\widehat{F})$. Write elements of $Z$ as $(x,y)\in H\oplus Q$ and characters as $(\eta,\theta)\in\widehat{H}\times\widehat{Q}$. Then
\[
F(\eta,\theta)=\sum_{y\in\pi_Q(Y)}F_y(\eta)\theta(y),
\qquad
F_y(\eta)=\sum_{x:(x,y)\in Y}\widehat{F}(x,y)\eta(x).
\]
Put $t=|\pi_Q(Y)|$. For $y\in\pi_Q(Y)$, let $s_y=|Y_y|$. Since $y\in\pi_Q(Y)$, character orthogonality implies that $F_y\not\equiv 0$. In fact, $|\supp(\widehat{F_y})|=s_y$. By Lemma~\ref{lemma:meshulam}, $F_y$ vanishes on at most a fraction $(s_y-1)/p(H)$ of $\widehat{H}$. For each $\eta$ with $F_y(\eta)\ne 0$, the function $F(\eta,\cdot)$ is nonzero and its Fourier support has size at most $t$. Since $s_y,t\le |X|<p(Z)\le\min\{p(H),q\}$, we can apply Lemma~\ref{lemma:meshulam} again. Choose $\eta$ and $\theta$ independently and uniformly from $\widehat{H}$ and $\widehat{Q}$, respectively. With $E=\{\eta\in\widehat{H}:F_y(\eta)\ne 0\}$, we obtain
\begin{equation}\label{eq:2}
\begin{split}
\mathbb{P}(F(\eta,\theta)=0)&\le \mathbb{P}(E^c)+\mathbb{P}(E)\frac{t-1}{q}\\
&\le \frac{s_y-1}{p(H)}+\frac{t-1}{q}\le \frac{s_y+t-2}{p(Z)}.
\end{split}
\end{equation}
If $t=1$, then $Y$ is contained in a fiber of $X$ of minimum positive cardinality. Since $X$ has at least two nonempty fibers, some largest fiber of $X$ is disjoint from $Y$. Thus $s_y\le |X|-m$, and \eqref{eq:2} gives the desired bound.

Suppose $t\ge 2$. Choose $y$ so that $s=s_y=\min_{z\in\pi_Q(Y)}s_z$, and let $X_{y_0}$ be a largest fiber of $X$. Since $X_{y_0}$ meets at most one of the $t$ nonempty fibers of $Y$,
\[
|X|-m=|X\setminus X_{y_0}|\ge |Y\setminus X_{y_0}|\ge (t-1)s.
\]
Consequently,
\[
s+t-2\le (t-1)s\le |X|-m,
\]
where the first inequality follows from $(t-2)(s-1)\ge 0$. The claim follows from \eqref{eq:2}.
\end{proof}

For $2\le j\le k$, suppose $\chi_1,\ldots,\chi_{j-1}$ have been chosen so that $D_{j-1}P_{j-1}\ne 0$ on the first $j-1$ entries of the two sequences. Let $D_j(\chi)$ and $P_j(\chi)$ denote the corresponding determinant and permanent on the first $j$ entries, with $\chi$ as the last character. Expansion along the last row gives
\begin{equation}\label{eq:3}
D_j(\chi)=\sum_{i=1}^j(-1)^{j+i}D_{j,i}\chi(a_i),
\qquad
P_j(\chi)=\sum_{i=1}^j P_{j,i}\chi(b_i),
\end{equation}
where $D_{j,i}$ and $P_{j,i}$ are the determinant and permanent of the submatrices of order $j-1$ obtained by deleting the last row and column $i$ in the respective matrices. Since the $a_i$ are distinct, $\widehat{D_j}(a_j)=D_{j-1}\ne 0$. Put $\mu=|\{i\in[j]:b_i=b_j\}|$. Deleting any column corresponding to $b_j$ gives a matrix that differs from the one obtained by deleting column $j$ only by a column permutation. By the invariance of the permanent under column permutations,
\[
\widehat{P_j}(b_j)=\sum_{\substack{i\in[j]\\ b_i=b_j}}P_{j,i}=\mu P_{j-1}\ne 0,
\]
where the last inequality holds over $\mathbb{C}$. Thus $a_j\in\supp(\widehat{D_j})$ and $b_j\in\supp(\widehat{P_j})$.

\begin{claim}\label{cl:2}
Suppose that $Z=H\oplus Q$, where $Q$ is the Sylow $q$-subgroup of $Z$ and $H\ne\{0\}$. If
\begin{equation}\label{eq:4}
m_Q(A)+m_Q(B)-2<p(H)
\qquad\text{and}\qquad
h_Q+r_Q-2<q,
\end{equation}
then the determinant and permanent in \eqref{eq:1} for $j=k$ can be made simultaneously nonzero.
\end{claim}

\begin{proof}
Put $\ell=|\pi_Q(A)|$ and order $A$ so that $\pi_Q(a_1),\ldots,\pi_Q(a_\ell)$ are distinct. As $\ell\le k<q$, the prime-power case gives $\ell$ characters of $Q$ for which $D_\ell P_\ell\ne 0$ on the projected sequences; the first sequence has distinct entries, while the second may have repetitions. Extend these characters to $Z$ trivially on $H$ and keep them fixed. If $\ell=k$, there is nothing to prove.

Suppose $\ell<j\le k$ and we have chosen $\chi_1,\ldots,\chi_{j-1}$ with $D_{j-1}P_{j-1}\ne 0$. Write the last character as $(\eta,\theta)\in\widehat{H}\times\widehat{Q}$. From each column indexed by $a_i$ with $\ell<i\le j$, subtract the column indexed by the unique $a_{i'}$ with $i'\le\ell$ and $\pi_Q(a_i)=\pi_Q(a_{i'})$. These operations do not change the determinant. Since the first $\ell$ characters are trivial on $H$, the resulting matrix takes the form
\[
\begin{pmatrix}
C & 0_{\ell\times(j-\ell)}\\
E & M
\end{pmatrix},
\]
where $C\in\mathbb{C}^{\ell\times\ell}$ is the fixed nonsingular submatrix on the first $\ell$ rows and columns, $E\in\mathbb{C}^{(j-\ell)\times\ell}$ and $M\in\mathbb{C}^{(j-\ell)\times(j-\ell)}$. In the last row of $M$, the column obtained from $(x,y)$ and its representative $(x',y)$ has entry $\theta(y)(\eta(x)-\eta(x'))$. Each such column comes from a fiber $A_y$ with $|A_y|\ge 2$. Since $D_j=\det C\det M$, expansion along this row shows that, for each fixed $\eta$,
\[
\supp(\widehat{D_j(\eta,\cdot)})\subseteq\{y\in Q:|A_y|\ge 2\}.
\]
Also, by \eqref{eq:3}, $\supp(\widehat{P_j(\eta,\cdot)})\subseteq\pi_Q(B)$. Thus these Fourier supports have sizes at most $h_Q$ and $r_Q$, respectively.

Write
\[
D_j(\eta,\theta)=\sum_{y\in Q}d_y(\eta)\theta(y),
\qquad
P_j(\eta,\theta)=\sum_{y\in Q}p_y(\eta)\theta(y).
\]
By \eqref{eq:3}, $|\supp(\widehat{d_{\pi_Q(a_j)}})|\le m_Q(A)$. Moreover, $d_{\pi_Q(a_j)}\not\equiv 0$, since the $H$-coordinate of $a_j$ occurs only once in its fiber and its Fourier coefficient is $D_{j-1}\ne 0$. Likewise, $|\supp(\widehat{p_{\pi_Q(b_j)}})|\le m_Q(B)$ and $p_{\pi_Q(b_j)}\not\equiv 0$, the Fourier coefficient at the $H$-coordinate of $b_j$ being $\mu P_{j-1}\ne 0$.

Since $1\le m_Q(A),m_Q(B)\le k<p(Z)\le p(H)$, we may apply Lemma~\ref{lemma:meshulam} to these two functions on $\widehat{H}$. By \eqref{eq:4}, the sum of the proportions of their zeros is at most $(m_Q(A)+m_Q(B)-2)/p(H)<1$. Choose $\eta$ so that
\[
d_{\pi_Q(a_j)}(\eta)p_{\pi_Q(b_j)}(\eta)\ne 0.
\]
Then $D_j(\eta,\cdot)$ and $P_j(\eta,\cdot)$ are nonzero. Since $h_Q,r_Q\le k<q$, another application of Lemma~\ref{lemma:meshulam} shows that the sum of the proportions of their zeros is at most $(h_Q+r_Q-2)/q<1$. Choose $\theta$ outside both zero sets and set $\chi_j=(\eta,\theta)$. This completes the induction on $j$.
\end{proof}

\begin{claim}\label{cl:3}
If $h_Q+r_Q\le q+1$ for every Sylow $q$-subgroup $Q$ of $Z$, then the determinant and permanent in \eqref{eq:1} for $j=k$ can be made simultaneously nonzero.
\end{claim}
\begin{proof}
We proceed by lexicographic induction on $(k,|Z|)$ over triples $(Z,A,\mathbf{b})$ satisfying both the hypotheses of Conjecture~\ref{conj:dkss} and the additional hypothesis of Claim~\ref{cl:3} for every Sylow subgroup. For $k=1$ take the trivial character, and for $Z$ of prime-power order use the result cited after \eqref{eq:1}. If all entries of $\mathbf{b}$ are equal, say to $b$, then
\[
P_k=k!\prod_{i=1}^k\chi_i(b)\ne 0.
\]
By orthogonality, the columns corresponding to $A$ in the character table of $Z$ are linearly independent; choose $k$ rows giving $D_k\ne 0$.

Thus we may assume that $b_i\ne b_j$ for some $i,j\in[k]$. By the Sylow decomposition, there is a Sylow subgroup $Q$ with $\pi_Q(b_i)\ne\pi_Q(b_j)$, so $r_Q\ge 2$. Write $Z=H\oplus Q$, where $H\ne\{0\}$ since $|Z|$ is not a prime power. If $|\pi_Q(A)|=1$, the projection $\pi_H$ onto $H$ is injective on $A$. Set $A'=\pi_H(A)$, $b_i'=\pi_H(b_i)$ for $i\in[k]$, $\mathbf{b}'=(b_1',\dots,b_k')$ and $B'=\operatorname{supp}(\mathbf{b}')$. For every Sylow subgroup $R$ of $H$, let $\pi_R^H$ be the projection from $H$ onto $R$. Since $\pi_R^H\circ\pi_H=\pi_R$ and $\pi_H$ is injective on $A$, for each $y\in R$ we have
\[
|\{a'\in A':\pi_R^H(a')=y\}|=|\{a\in A:\pi_R(a)=y\}|,\qquad
\pi_R^H(B')=\pi_R(B).
\]
In particular, the quantities $h_R$ and $r_R$ for the projected triple are unchanged. Keeping all $k$ entries of the projected sequence, we may apply induction in $H$, since $k<p(Z)\le p(H)$ and $|H|<|Z|$. Extending the resulting characters to $Z$ trivially on $Q$ gives the required characters.

Hence we may assume that $|\pi_Q(A)|,|\pi_Q(B)|\ge 2$. If $m_Q(A)+m_Q(B)-2<p(H)$, apply Claim~\ref{cl:2}, as $h_Q+r_Q-2\le q-1$. Otherwise,
\[
m_Q(A)+m_Q(B)\ge p(H)+2.
\]
Since permuting either sequence does not affect nonvanishing, we may take $a_k$ and $b_k$ from fibers of $A$ and $B$, respectively, of minimum positive cardinality under $\pi_Q$. Delete these two entries, putting $A'=A\setminus\{a_k\}$, $\mathbf{b}'=(b_1,\dots,b_{k-1})$ and $B'=\operatorname{supp}(\mathbf{b}')\subseteq B$. For every Sylow subgroup, neither the number of fibers of $A$ containing at least two elements nor the number of distinct projections of entries of $\mathbf{b}$ increases. Thus the new triple satisfies the additional hypothesis of the claim. By induction on $k$, choose $\chi_1,\dots,\chi_{k-1}$ with $D_{k-1}P_{k-1}\ne 0$.

By \eqref{eq:3}, $\operatorname{supp}(\widehat{D_k})\subseteq A$ and $\operatorname{supp}(\widehat{P_k})\subseteq B$, with $a_k\in\operatorname{supp}(\widehat{D_k})$ and $b_k\in\operatorname{supp}(\widehat{P_k})$. Applying Claim~\ref{cl:1} to both functions of the last character, we find that the sum of the proportions of zeros is at most
\[
\frac{k-m_Q(A)+|B|-m_Q(B)}{p(Z)}
\le \frac{2k-p(H)-2}{p(Z)}
\le \frac{p(Z)-4}{p(Z)}<1,
\]
as $k\le p(Z)-1$ and $p(H)\ge p(Z)$. Choose $\chi_k$ outside both zero sets.
\end{proof}

\begin{claim}\label{cl:4}
If $h_Q+r_Q\ge k$ for some Sylow subgroup $Q$ of $Z$, then the pairing in Conjecture~\ref{conj:dkss} exists.
\end{claim}

\begin{proof}
Since $0\le k-r_Q\le h_Q$, we may mark one element in each of $k-r_Q$ distinct fibers of $A$ containing at least two elements, leaving $r_Q$ elements unmarked. Select one index of $\mathbf{b}$ for each of the $r_Q$ distinct values of its projection onto $Q$. We refer to the indices of $\mathbf{b}$ as selected or unselected according to this initial choice, irrespective of their subsequent positions.

Since $Q$ is abelian, by \cite[Corollary 1.7]{ref4} with the roles of the two sequences interchanged, the distinct projections of the selected entries can be paired with the projections of the unmarked elements to give distinct projected sums. If $k=r_Q$, we are done. Otherwise the marked elements have distinct projections, and the same result pairs them with the unselected entries to give distinct projected sums. Both applications are in $Q$ with positive sequence lengths at most $k<q$. Since $k>r_Q\ge 1$ and $p(Z)>k$, the order of $Z$ is odd, so $2\delta\ne 0$ whenever $\delta\ne 0$.

Denote the resulting pairing by a bijection $f:[k]\to A$, where $b_i$ is paired with $f(i)$, and put $c_i=\pi_Q(f(i)+b_i)$. The $c_i$ are pairwise distinct among the selected indices, and likewise among the unselected indices. Define
\[
\mathcal C=\{\{i,j\}\subseteq[k]:i\ne j,\ c_i=c_j\}.
\]
For each $y\in Q$, at most two indices $i$ satisfy $c_i=y$. Thus the pairs in $\mathcal C$ are pairwise disjoint, and each consists of one selected and one unselected index. By a switch we mean an exchange of the entries assigned to two elements of the same fiber of $A$. More precisely, if $\pi_Q(f(i))=\pi_Q(f(j))$, replacing $f$ by the bijection $f'$ with $f'(i)=f(j)$, $f'(j)=f(i)$ and $f'(u)=f(u)$ for $u\notin\{i,j\}$ gives
\[
\pi_Q(f'(i)+b_i)=c_i,\qquad \pi_Q(f'(j)+b_j)=c_j.
\]
Hence the fiber containing each indexed entry, all $c_i$ and the set $\mathcal C$ remain unchanged under switches. It suffices to make the two sums corresponding to each pair in $\mathcal C$ distinct in $Z$.

First consider the pairs $\{i,j\}\in\mathcal C$ for which $f(i)$ and $f(j)$ lie in the same fiber. If the sums coincide, say $x+b_i=y+b_j=s$, where $x=f(i)$ and $y=f(j)$, put $\delta=y-x\in\ker\pi_Q\setminus\{0\}$. Switching the two entries gives sums $s+\delta$ and $s-\delta$, which are distinct since $2\delta\ne 0$. Each fiber treated here has just one marked element and initially just one unselected index. This index belongs to no other pair in $\mathcal C$, so these switches take place in distinct fibers. Keep every entry in these fibers fixed henceforth. Although another selected index in such a fiber may belong to a pair in $\mathcal C$ corresponding to distinct fibers, its unselected partner must lie in a different fiber and will be dealt with below.

For each remaining marked element whose unselected index belongs to a pair in $\mathcal C$ corresponding to distinct fibers, choose an unmarked element in its fiber, which is possible since the fiber contains at least two elements. If there are no such marked elements, we are done. Otherwise, denote the resulting pairs by $(x_i,y_i)$, $i\in[m]$, with $x_i$ marked. As the $x_i$ lie in distinct fibers and $y_i$ lies in the fiber of $x_i$, the pairs are disjoint and avoid the fibers already treated. Let $u_i$ and $v_i$ be the unselected and selected indices at $x_i$ and $y_i$, respectively, after the switches just described. Put $\delta_i=y_i-x_i\in\ker\pi_Q\setminus\{0\}$, $s_i=x_i+b_{u_i}$ and $t_i=y_i+b_{v_i}$. For $\varepsilon_i\in\{0,1\}$, switch the entries at $x_i$ and $y_i$ if $\varepsilon_i=1$ and leave them unchanged otherwise. The sums corresponding to the indices $u_i$ and $v_i$, respectively, become
\begin{equation}\label{eq:5}
s_i+\varepsilon_i\delta_i,\qquad t_i-\varepsilon_i\delta_i.
\end{equation}
All entries outside the pairs are kept fixed.

Let $\mathcal D$ be the digraph with vertex set $[m]$. For each $i\in[m]$, let $w_i$ be the unique index such that $\{u_i,w_i\}\in\mathcal C$. If $w_i$ is fixed, with sum $z_i$, we require $s_i+\varepsilon_i\delta_i\ne z_i$. Otherwise $w_i=v_j$ for some $j\ne i$ (since the two entries of this pair lie in distinct fibers); put an arc from $i$ to $j$. By \eqref{eq:5}, we require
\begin{equation}\label{eq:6}
\varepsilon_i\delta_i+\varepsilon_j\delta_j\ne t_j-s_i.
\end{equation}
Since each $u_i$ belongs to exactly one pair in $\mathcal C$, we have $d_{\mathcal D}^+(i)\le 1$, and a vertex of outdegree zero has a constraint with a fixed entry. Since each selected index $v_i$ belongs to at most one pair in $\mathcal C$, we also have $d_{\mathcal D}^-(i)\le 1$. Consequently the weak components of $\mathcal D$ are directed paths (possibly of length zero) and directed cycles (possibly of length two).

For an arc $(i,j)$, either choice of $\varepsilon_j$ leaves at least one choice of $\varepsilon_i$ satisfying \eqref{eq:6}, since the two possible left-hand sides differ by $\delta_i\ne 0$; the converse holds as well, since $\delta_j\ne 0$. At the terminal vertex of a directed path, at most one value is forbidden since its difference is nonzero. Choose a value satisfying its constraint and proceed backward along the path.

Now consider a directed cycle. If for some arc $(i,j)$ at most one assignment in $\{0,1\}^2$ violates \eqref{eq:6}, choose $\varepsilon_i=1-\alpha$ if the unique violating assignment is $(\alpha,\beta)$, and choose either value of $\varepsilon_i$ if no assignment violates \eqref{eq:6}. Then the constraint for this arc holds for both values of $\varepsilon_j$. Deleting that arc leaves a directed path ending at $i$. With $\varepsilon_i$ fixed as above, choose the remaining values in reverse order on this path. All constraints on the cycle are then satisfied.

It remains to consider a directed cycle on which exactly two assignments violate \eqref{eq:6} for every arc. For an arc $(i,j)$, the two violating assignments cannot agree in either coordinate. If they are $(0,0)$ and $(1,1)$, then $0=t_j-s_i=\delta_i+\delta_j$, so $\delta_j=-\delta_i$, and \eqref{eq:6} holds precisely when $\varepsilon_i\ne\varepsilon_j$. If they are $(0,1)$ and $(1,0)$, then $\delta_j=t_j-s_i=\delta_i$, and \eqref{eq:6} holds precisely when $\varepsilon_i=\varepsilon_j$. Since $2\delta_i\ne 0$, in either case \eqref{eq:6} is equivalent to
\[
(-1)^{\varepsilon_i}\delta_i=(-1)^{\varepsilon_j}\delta_j.
\]
Fix a vertex of the cycle and denote its difference by $\delta$. All differences on the cycle lie in $\{\delta,-\delta\}$. For each $i$ on the cycle choose $\varepsilon_i$ such that $(-1)^{\varepsilon_i}\delta_i=\delta$. This satisfies \eqref{eq:6} on every arc.

Perform the chosen switches. The sums corresponding to pairs in $\mathcal C$ within a single fiber remain distinct, since every entry in such a fiber has been kept fixed. Every other pair in $\mathcal C$ has unselected index $u_i$ for some $i\in[m]$. If the selected index is fixed, the constraint at the terminal vertex of a directed path ensures that the two sums are distinct; otherwise the constraint \eqref{eq:6} for the corresponding arc does so. Finally, entries with distinct projected sums retain distinct projected sums under the switches and therefore cannot give equal sums in $Z$. The claim follows.
\end{proof}

\begin{proof}[Completion of the proof of Theorem~\ref{thm:main}]
If $h_Q+r_Q\ge k$ for some Sylow subgroup $Q$, apply Claim~\ref{cl:4}. Otherwise $h_Q+r_Q<k<p(Z)\le q$ for every Sylow $q$-subgroup $Q$. In particular, $h_Q+r_Q\le q+1$ for each such $Q$. By Claim~\ref{cl:3}, there are characters with $D_kP_k\ne 0$, and the theorem follows from \cite[Proposition 2.2]{ref4}.
\end{proof}

\section{AI Declaration and Acknowledgments}
\medskip
\noindent\textbf{AI Declaration}\ 
This paper originated in a series of discussions with a generative AI tool
as the authors worked through the papers~\cite{ref4,ref6}. These discussions
led to the argument presented here. The tool produced the initial draft
of the manuscript, and the authors then added further details to the proof.
The proof of the main theorem has been formally verified in Lean. The Introduction and the discussion of all the works cited in this paper
reflect the authors' reading and interpretation of the literature and may
be helpful to interested readers who are new to the field.

\medskip
\noindent\textbf{Acknowledgments}\ The second author thanks Zhi-Wei Sun
for maintaining his personal website
(\url{http://maths.nju.edu.cn/~zwsun}).
The second author learned most of what he knows about combinatorial
number theory, particularly about the DKSS conjecture, from Sun's website.
It was also through this website that he learned of the paper~\cite{ref8}.

\end{document}